\documentclass[a4paper,reqno,oneside,12pt]{amsart}
\usepackage[margin=1in]{geometry}
\usepackage{amssymb,mathtools}
\usepackage{tikz}
\usepackage[colorlinks=true,linkcolor=blue!55!black,citecolor=blue!55!black,
            urlcolor=blue!55!black]{hyperref}
\definecolor{ink}{HTML}{142B3D}
\definecolor{sea}{HTML}{006962}
\definecolor{slate}{HTML}{435B70}
\definecolor{indigo}{HTML}{2853A1}
\definecolor{rust}{HTML}{B74725}
\definecolor{sand}{HTML}{FEEBD8}

\newcommand{\unitshape}{%
(1.07669,0.19753)%
 .. controls (1.07669,0.22778) and (1.07545,0.25096) .. (1.07372,0.27069)%
 .. controls (1.07200,0.29042) and (1.06975,0.30664) .. (1.06715,0.32140)%
 .. controls (1.06455,0.33616) and (1.06158,0.34940) .. (1.05811,0.36235)%
 .. controls (1.05464,0.37530) and (1.05067,0.38794) .. (1.04581,0.40131)%
 .. controls (1.04094,0.41468) and (1.03519,0.42877) .. (1.02767,0.44489)%
 .. controls (1.02015,0.46101) and (1.01088,0.47919) .. (0.99821,0.50113)%
 .. controls (0.98554,0.52307) and (0.96933,0.54899) .. (0.94798,0.57949)%
 .. controls (0.92662,0.60999) and (0.89980,0.64526) .. (0.86992,0.68088)%
 .. controls (0.84004,0.71649) and (0.80762,0.75172) .. (0.77805,0.78129)%
 .. controls (0.74849,0.81085) and (0.72196,0.83479) .. (0.69960,0.85355)%
 .. controls (0.67725,0.87231) and (0.65880,0.88620) .. (0.64297,0.89728)%
 .. controls (0.62714,0.90836) and (0.61386,0.91668) .. (0.60194,0.92356)%
 .. controls (0.59001,0.93045) and (0.57944,0.93588) .. (0.56945,0.94054)%
 .. controls (0.55945,0.94521) and (0.55004,0.94908) .. (0.54061,0.95251)%
 .. controls (0.53119,0.95594) and (0.52177,0.95892) .. (0.51168,0.96162)%
 .. controls (0.50159,0.96433) and (0.49087,0.96676) .. (0.47827,0.96898)%
 .. controls (0.46567,0.97120) and (0.45134,0.97323) .. (0.43218,0.97491)%
 .. controls (0.41303,0.97658) and (0.38946,0.97800) .. (0.35270,0.97800)%
 .. controls (0.31593,0.97800) and (0.26561,0.97680) .. (0.18340,0.96961)%
 .. controls (0.10120,0.96242) and (-0.02062,0.94737) .. (-0.14924,0.92469)%
 .. controls (-0.27787,0.90201) and (-0.39745,0.87450) .. (-0.47708,0.85316)%
 .. controls (-0.55672,0.83182) and (-0.60431,0.81577) .. (-0.63870,0.80325)%
 .. controls (-0.67309,0.79073) and (-0.69455,0.78142) .. (-0.71172,0.77341)%
 .. controls (-0.72889,0.76541) and (-0.74135,0.75875) .. (-0.75202,0.75259)%
 .. controls (-0.76270,0.74643) and (-0.77146,0.74078) .. (-0.77940,0.73522)%
 .. controls (-0.78734,0.72965) and (-0.79443,0.72419) .. (-0.80116,0.71854)%
 .. controls (-0.80789,0.71289) and (-0.81425,0.70707) .. (-0.82055,0.70078)%
 .. controls (-0.82684,0.69449) and (-0.83305,0.68774) .. (-0.83945,0.68011)%
 .. controls (-0.84585,0.67249) and (-0.85243,0.66400) .. (-0.85951,0.65388)%
 .. controls (-0.86660,0.64376) and (-0.87419,0.63204) .. (-0.88278,0.61716)%
 .. controls (-0.89137,0.60228) and (-0.90097,0.58430) .. (-0.91228,0.56006)%
 .. controls (-0.92358,0.53582) and (-0.93668,0.50519) .. (-0.95184,0.46355)%
 .. controls (-0.96700,0.42190) and (-0.98439,0.36828) .. (-1.00155,0.30426)%
 .. controls (-1.01870,0.24023) and (-1.03513,0.16643) .. (-1.04718,0.09809)%
 .. controls (-1.05923,0.02975) and (-1.06688,-0.03166) .. (-1.07117,-0.08067)%
 .. controls (-1.07546,-0.12968) and (-1.07669,-0.16728) .. (-1.07669,-0.19753)%
 .. controls (-1.07669,-0.22778) and (-1.07545,-0.25096) .. (-1.07372,-0.27069)%
 .. controls (-1.07200,-0.29042) and (-1.06975,-0.30664) .. (-1.06715,-0.32140)%
 .. controls (-1.06455,-0.33616) and (-1.06158,-0.34940) .. (-1.05811,-0.36235)%
 .. controls (-1.05464,-0.37530) and (-1.05067,-0.38794) .. (-1.04581,-0.40131)%
 .. controls (-1.04094,-0.41468) and (-1.03519,-0.42877) .. (-1.02767,-0.44489)%
 .. controls (-1.02015,-0.46101) and (-1.01088,-0.47919) .. (-0.99821,-0.50113)%
 .. controls (-0.98554,-0.52307) and (-0.96933,-0.54899) .. (-0.94798,-0.57949)%
 .. controls (-0.92662,-0.60999) and (-0.89980,-0.64526) .. (-0.86992,-0.68088)%
 .. controls (-0.84004,-0.71649) and (-0.80762,-0.75172) .. (-0.77805,-0.78129)%
 .. controls (-0.74849,-0.81085) and (-0.72196,-0.83479) .. (-0.69960,-0.85355)%
 .. controls (-0.67725,-0.87231) and (-0.65880,-0.88620) .. (-0.64297,-0.89728)%
 .. controls (-0.62714,-0.90836) and (-0.61386,-0.91668) .. (-0.60194,-0.92356)%
 .. controls (-0.59001,-0.93045) and (-0.57944,-0.93588) .. (-0.56945,-0.94054)%
 .. controls (-0.55945,-0.94521) and (-0.55004,-0.94908) .. (-0.54061,-0.95251)%
 .. controls (-0.53119,-0.95594) and (-0.52177,-0.95892) .. (-0.51168,-0.96162)%
 .. controls (-0.50159,-0.96433) and (-0.49087,-0.96676) .. (-0.47827,-0.96898)%
 .. controls (-0.46567,-0.97120) and (-0.45134,-0.97323) .. (-0.43218,-0.97491)%
 .. controls (-0.41303,-0.97658) and (-0.38946,-0.97800) .. (-0.35270,-0.97800)%
 .. controls (-0.31593,-0.97800) and (-0.26561,-0.97680) .. (-0.18340,-0.96961)%
 .. controls (-0.10120,-0.96242) and (0.02062,-0.94737) .. (0.14924,-0.92469)%
 .. controls (0.27787,-0.90201) and (0.39745,-0.87450) .. (0.47708,-0.85316)%
 .. controls (0.55672,-0.83182) and (0.60431,-0.81577) .. (0.63870,-0.80325)%
 .. controls (0.67309,-0.79073) and (0.69455,-0.78142) .. (0.71172,-0.77341)%
 .. controls (0.72889,-0.76541) and (0.74135,-0.75875) .. (0.75202,-0.75259)%
 .. controls (0.76270,-0.74643) and (0.77146,-0.74078) .. (0.77940,-0.73522)%
 .. controls (0.78734,-0.72965) and (0.79443,-0.72419) .. (0.80116,-0.71854)%
 .. controls (0.80789,-0.71289) and (0.81425,-0.70707) .. (0.82055,-0.70078)%
 .. controls (0.82684,-0.69449) and (0.83305,-0.68774) .. (0.83945,-0.68011)%
 .. controls (0.84585,-0.67249) and (0.85243,-0.66400) .. (0.85951,-0.65388)%
 .. controls (0.86660,-0.64376) and (0.87419,-0.63204) .. (0.88278,-0.61716)%
 .. controls (0.89137,-0.60228) and (0.90097,-0.58430) .. (0.91228,-0.56006)%
 .. controls (0.92358,-0.53582) and (0.93668,-0.50519) .. (0.95184,-0.46355)%
 .. controls (0.96700,-0.42190) and (0.98439,-0.36828) .. (1.00155,-0.30426)%
 .. controls (1.01870,-0.24023) and (1.03513,-0.16643) .. (1.04718,-0.09809)%
 .. controls (1.05923,-0.02975) and (1.06688,0.03166) .. (1.07117,0.08067)%
 .. controls (1.07546,0.12968) and (1.07669,0.16728) .. (1.07669,0.19753) --cycle%
}

\newcommand{\separatingline}{%
\begin{tikzpicture}[scale=.55,font=\small,line join=round,line cap=round]
 \foreach \cx/\cy/\col in {-2.56007/.55742/indigo,3.90007/1.74258/rust}{
  \begin{scope}[shift={(\cx,\cy)},scale=3]
   \path[draw=\col,fill=\col!5,line width=.9pt] \unitshape;
  \end{scope}
  \begin{scope}[shift={(\cx,\cy)},scale=2]
   \path[draw=\col,fill=\col!14,line width=.95pt,dashed] \unitshape;
  \end{scope}
 }
 \path[draw=ink,fill=sand,fill opacity=.85,line width=.95pt] \unitshape;
 \draw[slate,dash pattern=on 4pt off 2pt,line width=.85pt] (0,-2.7)--(0,5.1) node[above] {$\ell$};
 \draw[ink,line width=.85pt] (.67,-2.7)--(.67,5.1) node[above] {$\ell'$};
 \fill[ink] (.67,1.15) circle(1.5pt);
 \draw[ink,line width=1.12pt] (0,0)--(.67,.31);
 \fill[ink] (0,0) circle(1.6pt) node[below left,inner sep=1.6pt] {$o$};
 \fill[ink] (.67,.31) circle(1.6pt) node[above left,inner sep=2.5pt] {$v$};
 \node[indigo] at (-2.83,2.89) {$K_a$};
 \node[indigo] at (-2.98,.58) {$K_a^-$};
 \node[rust] at (4.35,4.16) {$K_b$};
 \node[rust] at (4.01,1.87) {$K_b^-$};
\end{tikzpicture}%
}

\newcommand{\midpointsection}{%
\begin{tikzpicture}[scale=.60,font=\small,line join=round,line cap=round]
 \begin{scope}[shift={(.42,2.25)},scale=2.95]
  \path[draw=sea,fill=sea!7,line width=1.05pt] \unitshape;
 \end{scope}
 \foreach \cx/\cy/\col in {-2.56007/.55742/indigo,3.90007/1.74258/rust}{
  \begin{scope}[shift={(\cx,\cy)},scale=2]
   \path[draw=\col,fill=\col,fill opacity=.125,line width=.95pt,dashed] \unitshape;
  \end{scope}
 }
 \draw[slate,dash pattern=on 4pt off 2pt,line width=.85pt] (0,-1.85)--(0,5.30) node[above] {$\ell$};
 \draw[slate,line width=.75pt] (-2.25,1.73)--(0,0)--(2.97,2.61);
 \draw[ink,line width=1.65pt] (-1.125,.865)--(1.485,1.305);
 \fill[ink] (-1.125,.865) circle(1.6pt) (1.485,1.305) circle(1.6pt);
 \fill[ink] (-2.25,1.73) circle(1.6pt) node[above right,inner sep=1.8pt] {$p$};
 \fill[ink] (2.97,2.61) circle(1.6pt) node[above left,inner sep=1.8pt] {$q$};
 \fill[ink] (0,0) circle(1.6pt) node[below left,inner sep=1.6pt] {$o$};
 \fill[ink] (0,1.054655) circle(2pt);
 \node[indigo] at (-3.28,.44) {$K_a^-$};
 \node[rust] at (4.66,1.75) {$K_b^-$};
 \node[sea] at (1.25,4.12) {$K_x^+$};
\end{tikzpicture}%
}

\newcommand{\oddcycles}{%
\begin{tikzpicture}[scale=1.02,line join=round,line cap=round,font=\small,
  dot/.style={circle,fill=ink,inner sep=1.7pt},
  match/.style={line width=1.8pt,indigo}]
\foreach \move/\stage in {0/0,7.88/1}{
 \begin{scope}[xshift=\move cm]
  \coordinate (x) at (-1.18,.68);
  \coordinate (X) at (-1.18,-.68);
  \coordinate (u) at (-2.45,-1.04);
  \coordinate (v) at (-3.22,-.02);
  \coordinate (w) at (-2.50,1.06);
  \coordinate (y) at (1.18,-.68);
  \coordinate (Y) at (1.18,.68);
  \coordinate (s) at (2.27,1.02);
  \coordinate (t) at (3.19,.14);
  \coordinate (q) at (2.60,-.96);
  \ifnum\stage=0
   \draw[sea,line width=1pt,fill=sea!5] (x)--(X)--(u)--(v)--(w)--cycle;
   \draw[sea,line width=1pt,fill=sea!5] (y)--(Y)--(s)--(t)--(q)--cycle;
   \draw[sea,line width=2pt] (x)--(X) (y)--(Y);
   \draw[indigo,line width=1.25pt] (x)--(y);
   \draw[rust,dashed,line width=1.2pt] (X)--(Y);
   \node[dot] at (0,0) {};
   \node[above=1.2pt,ink] at (0,0) {$z$};
   \node[sea] at (-2.12,0) {$C$};
   \node[sea] at (2.12,0) {$C'$};
  \else
   \draw[slate!45,densely dotted,line width=.8pt] (x)--(X)--(u)--(v)--(w)--cycle
      (y)--(Y)--(s)--(t)--(q)--cycle;
   \draw[match] (x)--(y) (X)--(u) (v)--(w) (Y)--(s) (t)--(q);
  \fi
  \foreach \p in {x,X,u,v,w,y,Y,s,t,q} \node[dot] at (\p) {};
  \node[above right,inner sep=2.5pt] at (x) {$x$};
  \node[below right,inner sep=2.5pt] at (X) {$x'$};
  \node[below left,inner sep=2.5pt] at (y) {$y$};
  \node[above left,inner sep=2.5pt] at (Y) {$y'$};
 \end{scope}
}
\end{tikzpicture}%
}

\newcommand{\reversecycle}{%
\begin{tikzpicture}[>=stealth,line cap=round,
 vertex/.style={circle,draw=ink,fill=white,inner sep=1.5pt,minimum size=16pt,font=\small},
 patharrow/.style={->,indigo,line width=1.05pt},
 extra/.style={->,rust,line width=1.15pt,densely dashed},
 tag/.style={font=\small,ink,inner sep=2pt}]
 \foreach \offset/\stage in {0/0,6.4/1}{
 \begin{scope}[xshift=\offset cm]
  \node[vertex] (a) at (0,0) {$1$};
  \node[vertex] (b) at (1.55,0) {$2$};
  \node[vertex] (c) at (3.65,.75) {$3$};
  \node[vertex] (d) at (3.65,-.75) {$4$};
  \draw[->,ink,line width=1pt] (a)--node[tag,above]{$\alpha$}(b);
  \ifnum\stage=0
    \draw[patharrow] (b)--node[tag,above]{$\beta$}(c);
    \draw[patharrow] (c)--node[tag,right]{$\gamma$}(d);
    \draw[extra] (d)--node[tag,below]{$\delta$}(b);
  \else
    \draw[patharrow] (b)--node[tag,below]{$\delta$}(d);
    \draw[patharrow] (d)--node[tag,right]{$\gamma$}(c);
    \draw[extra] (c)--node[tag,above]{$\beta$}(b);
  \fi
 \end{scope}}
 \node[ink] at (5.15,0) {$\longleftrightarrow$};
 \end{tikzpicture}%
}

\newcommand{\medianpicture}{%
\begin{tikzpicture}[scale=.94,font=\small,line cap=round,line join=round,
 redpt/.style={circle,fill=rust,draw=white,line width=.55pt,inner sep=0pt,minimum size=7pt},
 bluept/.style={rectangle,fill=indigo,draw=white,line width=.55pt,inner sep=0pt,minimum size=6.5pt}]
 \foreach \off/\stage in {0/0,8.25/1}{
 \begin{scope}[xshift=\off cm]
  \coordinate (a) at (-2.25,1.12);
  \coordinate (b) at (-1.56,-.96);
  \coordinate (c) at (2.25,-1.12);
  \coordinate (d) at (1.56,.96);
  \draw[slate,->,>=stealth] (-3.4,0)--(3.48,0) node[above,inner sep=2pt] {$\ell$};
  \ifnum\stage=0
   \foreach \x/\y in {-2.25/1.12,-1.56/-.96,2.25/-1.12,1.56/.96}{
    \draw[slate,densely dotted,semithick] ({\x-\y/sqrt(3)},0)--(\x,\y)--({\x+\y/sqrt(3)},0);
    \foreach \s in {-1,1} \fill[sea] ({\x+\s*\y/sqrt(3)},0) circle(1.5pt);
   }
   \foreach \s/\pair in {-1/ab,1/cd}{
    \draw[sea,very thick] ({\s*(2.25+1.12/sqrt(3))},0)--({\s*(1.56-.96/sqrt(3))},0);
    \node[sea] at ({\s*2.76},{\s*.38}) {$I(\pair)$};
   }
   \draw[ink,very thick] (a)--(b) (c)--(d);
   \fill[ink] (0,0) circle(1.65pt) node[above] {$p$};
  \else
   \draw[sea,thick,dashed] ({-1.53/sqrt(3)},-1.53)--({1.53/sqrt(3)},1.53);
   \draw[sea,thick,dashed] ({1.53/sqrt(3)},-1.53)--({-1.53/sqrt(3)},1.53);
   \node[sea] at (1.16,.48) {$x_2=t$};
   \node[sea] at (-1.31,.48) {$x_3=-t$};
   \draw[ink,very thick] (a)--(d) (c)--(b);
   \fill[ink] (0,0) circle(1.65pt) node[below=4.8pt] {$p$};
  \fi
  \node[redpt,label=above:$a$] at (a) {};
  \node[bluept,label=below:$b$] at (b) {};
  \node[redpt,label=below:$c$] at (c) {};
  \node[bluept,label=above:$d$] at (d) {};
  \node[ink] at (0,-1.95) {\ifnum\stage=0 (A)\else (B)\fi};
 \end{scope}}
\end{tikzpicture}%
}

\newcommand{\shortenpaths}{%
\begin{tikzpicture}[scale=.89,>=stealth,font=\small,
  line cap=round,line join=round,
  oldstep/.style={->,ink,line width=1pt,shorten >=1.2pt},
  newstep/.style={->,rust,dash pattern=on 4pt off 2pt,
                  line width=1.2pt,shorten >=1.2pt}]
 \foreach \k/\offset in {0/0,1/7.4}{
  \begin{scope}[xshift=\offset cm]
   \coordinate (p) at (0,0);
   \coordinate (q) at (2.4,0);
   \coordinate (w) at (1.2,{-1.2*sqrt(3)});
   \fill[sand!65] (p)--(q)--(w)--cycle;
   \ifnum\k=0
    \coordinate (a) at (3.6,{1.2*sqrt(3)});
    \draw[oldstep] (a)--(q);
    \draw[oldstep] (q)--node[right=2pt] {$\delta u_1$}(w);
    \draw[oldstep] (w)--node[left=2pt] {$\delta u_3$}(p);
    \draw[newstep] (p)--node[above=2pt] {$\delta u_2$}(q);
    \fill[ink] (a) circle(1.7pt) node[right=2pt] {$a\in A$};
   \else
    \coordinate (b) at (1.2,{1.2*sqrt(3)});
    \draw[newstep] (q)--node[right=2pt] {$\delta u_1$}(w);
    \draw[newstep] (w)--node[left=2pt] {$\delta u_3$}(p);
    \draw[oldstep] (p)--node[above=2pt] {$\delta u_2$}(q);
    \draw[oldstep] (q)--(b);
    \fill[ink] (b) circle(1.7pt) node[right=2pt] {$b\notin N(A)$};
   \fi
   \fill[ink] (p) circle(1.7pt) node[left=2pt] {$p$};
   \fill[ink] (q) circle(1.7pt) node[right=2pt] {$q$};
  \end{scope}
 }
\end{tikzpicture}%
}

\newcommand{\equalityregion}{%
\begin{tikzpicture}[scale=.92,>=stealth,font=\small,line cap=round,line join=round]
 \begin{scope}[shift={(-4.15,-1.84)}]
  \coordinate (v1) at (0,{1.55*sqrt(3)});
  \coordinate (v2) at (-1.55,0);
  \coordinate (v3) at (1.55,0);
  \fill[sea!7] (v1)--(v2)--(v3)--cycle;
  \draw[->,ink,line width=1pt] (v1)--node[left=2pt]{$u_1$}(v2);
  \draw[->,ink,line width=1pt] (v2)--node[below=2pt]{$u_2$}(v3);
  \draw[->,ink,line width=1pt] (v3)--node[right=2pt]{$u_3$}(v1);
  \node[ink] at (0,.9) {$T$};
 \end{scope}
 \begin{scope}[xshift=.75cm]
  \coordinate (a) at (0,0);
  \coordinate (b) at (3,{-sqrt(3)});
  \coordinate (c) at (-1,{-sqrt(3)});
  \coordinate (d) at (4,0);
  \coordinate (p) at (1.65,-.43);
  \fill[sea!18] (a)--(c)--(b)--(d)--cycle;
  \draw[indigo,line width=1pt] (c)--(1,{sqrt(3)})--(b)--cycle;
  \draw[rust,line width=1pt,dashed] (a)--(2,{-2*sqrt(3)})--(d)--cycle;
  \draw[ink,line width=.65pt] (a)--(b);
  \fill[ink] (c) circle(1.8pt) node[below left] {$c$};
  \node[indigo,right] at (1.7,1.08) {$T_+(ab)$};
  \node[rust,left] at (1.3,-2.8) {$T_-(ab)$};
  \fill[ink] (a) circle(1.8pt) node[above left] {$a$};
  \fill[ink] (b) circle(1.8pt) node[below right] {$b$};
  \fill[ink] (p) circle(1.8pt) node[right,inner sep=2.5pt] {$p$};
 \end{scope}
\end{tikzpicture}%
}

\newcommand{\planehexagon}[1][1]{%
\begin{tikzpicture}[font=\small,line cap=round,line join=round,>=stealth,
  x={(-.51699cm,-.99463cm)},y={(2.59908cm,-.19784cm)},z={(0cm,2.44828cm)},
  cube/.style={draw=slate,line width=.87pt},
  axis/.style={black,->,line width=.7pt},
  tick/.style={black,font=\footnotesize,inner sep=2.2pt},
  coord/.style={ink,inner sep=3.7pt}]
 \path[draw=slate!42,fill=slate!7,line width=.45pt]
   (.845,-2.335,1.49)--(-2.335,.845,1.49)--
   (-.845,2.335,-1.49)--(2.335,-.845,-1.49)--cycle;
 \coordinate (O) at (0,0,0);
 \coordinate (N) at (1,1,1);  \coordinate (Np) at (-1,-1,-1);
 \coordinate (U) at (1,1,-1); \coordinate (Up) at (-1,-1,1);
 \coordinate (W) at (1,-1,1); \coordinate (Wp) at (-1,1,-1);
 \coordinate (Y) at (-1,1,1); \coordinate (Yp) at (1,-1,-1);
 \coordinate (A) at (1,0,-1); \coordinate (D) at (-1,0,1);
 \coordinate (B) at (1,-1,0); \coordinate (E) at (-1,1,0);
 \coordinate (C) at (0,-1,1); \coordinate (F) at (0,1,-1);
 \coordinate (P) at ({2/3},{-1/3},{-1/3});
 \coordinate (Q) at ({-1/3},{2/3},{-1/3});
 \coordinate (R) at ({-1/3},{-1/3},{2/3});
 \def\hexpath{(A)--(B)--(C)--(D)--(E)--(F)--cycle}
 \def\tripath{(P)--(Q)--(R)--cycle}
 \fill[slate!14] (F)--(U)--(A)--cycle (B)--(W)--(C)--cycle (D)--(Y)--(E)--cycle;
 \fill[white] (A)--(Yp)--(B)--cycle (C)--(Up)--(D)--cycle (E)--(Wp)--(F)--cycle;
 \fill[sea!12] \hexpath;
 \fill[indigo!8] \tripath;
 \draw[slate!57,line width=.65pt,dash pattern=on 2.1pt off 2.1pt]
   (Up)--(Np)--(Wp) (Np)--(Yp);
 \draw[black,line width=.55pt,dash pattern=on 3.3pt off 2.7pt]
   (-4,0,0)--(O) (0,-1.91,0)--(O) (0,0,-1.84)--(O);
 \draw[cube,slate!77] (A)--(Yp)--(B) (C)--(Up)--(D) (E)--(Wp)--(F);
 \draw[sea,line width=1.1pt] \hexpath;
 \draw[indigo,line width=1pt] \tripath;
 \draw[cube,preaction={draw=white,line width=1.9pt}] (U)--(N)--(W) (N)--(Y);
 \draw[cube] (F)--(U)--(A) (B)--(W)--(C) (D)--(Y)--(E);
 \node[slate,above=5pt,xshift=-6pt,inner sep=2pt] at (Y) {$[-1,1]^3$};
 \draw[axis] (O)--(4.65,0,0) node[left] {$x_1$};
 \draw[axis] (O)--(0,2.38,0) node[above] {$x_2$};
 \draw[axis] (O)--(0,0,2.29) node[right] {$x_3$};
 \foreach \k in {-1,1}{
   \draw[black,line width=.7pt] (\k,0,0) ++(-1.69pt,.88pt)--++(3.38pt,-1.76pt);
   \draw[black,line width=.7pt] (0,\k,0) ++(-.14pt,-1.9pt)--++(.28pt,3.8pt);
   \draw[black,line width=.7pt] (0,0,\k) ++(-1.9pt,0pt)--++(3.8pt,0pt);
   \node[tick,above=1pt] at (0,\k,0) {$\k$};
   \node[tick,left=1pt] at (0,0,\k) {$\k$};
 }
 \node[tick,left=1pt,yshift=2pt] at (1,0,0) {$1$};
 \node[tick,right=1pt,yshift=-1pt] at (-1,0,0) {$-1$};
 \foreach \p in {A,B,C,D,E,F,P,Q,R,O} \fill[ink] (\p) circle(1.7pt);
 \node[tick,below right=1pt] at (O) {$0$};
 \node[slate,font=\large] at (.63,-1.59,.96) {$V$};
 \node[sea,font=\normalsize] at (.235,.465,-.70) {$T-T$};
 \node[indigo,font=\normalsize] at (-.06,-.215,.275) {$T$};
 \ifnum#1=1\relax
   \node[coord,below=6pt,xshift=-13pt] at (A) {$(1,0,-1)$};
   \node[coord,left] at (B) {$(1,-1,0)$};
   \node[coord,above left] at (C) {$(0,-1,1)$};
   \node[coord,above=6pt,xshift=13pt] at (D) {$(-1,0,1)$};
   \node[coord,right] at (E) {$(-1,1,0)$};
   \node[coord,below right] at (F) {$(0,1,-1)$};
 \fi
\end{tikzpicture}%
}

\newcommand{\matchingedges}[1][1]{%
\begin{tikzpicture}[font=\small,line cap=round,line join=round,
  ptlabel/.style={text=ink,inner sep=3.6pt},
  positive/.style={draw=indigo,line width=1pt}]
  \coordinate (z) at ({-sqrt(3)},1);
  \coordinate (x) at ({ sqrt(3)},1);
  \coordinate (y) at (0,-2);
  \coordinate (o) at (0,0);
  \ifnum#1=1\relax
    \draw[slate!83,line width=.65pt,dash pattern=on 3pt off 2.4pt]
      (x)--(z)--(y);
    \path[positive,fill=indigo!9]
      (x)--(y)--({2*sqrt(3)},-2)--cycle;
    \path[positive,fill=indigo!20,fill opacity=.45]
      (o)--({-4/sqrt(3)},0)--({-2/sqrt(3)},2)--cycle;
    \node[slate] at ({1/sqrt(3)},.5) {$-T$};
    \node[indigo,font=\footnotesize]
      at ({sqrt(3)},-1) {$T_+(xy)$};
    \node[indigo,font=\scriptsize,scale=.80]
      at ({-2/sqrt(3)},1.19) {$T_+(zo)$};
  \fi
  \draw[black,line width=2pt] (x)--(y) (z)--(o);
  \foreach \p in {x,y,z,o} \fill[ink] (\p) circle(1.7pt);
  \node[ptlabel,above left]  at (z) {$z$};
  \node[ptlabel,above right] at (x) {$x$};
  \node[ptlabel,below] at (y) {$y$};
  \node[ptlabel,below] at (o) {$o$};
\end{tikzpicture}%
}

\newtheorem{theorem}{Theorem}
\newtheorem{lemma}[theorem]{Lemma}
\newtheorem{claim}[theorem]{Claim}

\theoremstyle{remark}
\newtheorem{remark}{Remark}

\newcommand{\RR}{\mathbb R}
\newcommand{\M}{\mathcal M}
\newcommand{\norm}[1]{\lVert #1\rVert}

\title[Max-sum matchings and intersecting homothets in the plane]
      {Max-sum matchings and\\ intersecting homothets in the plane}
\author[P.~Carrus]{Parker Carrus}
\address[P.~Carrus]{Department of Mathematics, Emory University, Atlanta, GA 30322, USA}
\email{pcarrus@emory.edu}
\author[G.~Johnston]{Griffin Johnston}
\address[G.~Johnston]{Department of Mathematics, Emory University, Atlanta, GA 30322, USA}
\email{john.johnston@emory.edu}
\author[O.~Pirahmad]{Olimjoni Pirahmad}
\address[O.~Pirahmad]{CEMSE Division, King Abdullah University of Science and Technology, Thuwal 23955, Saudi Arabia}
\email{pirahmad.olimjoni@kaust.edu.sa}
\author[A.~Polyanskii]{Alexander Polyanskii}
\address[A.~Polyanskii]{Department of Mathematics, Emory University, Atlanta, GA 30322, USA}
\email{apolian@emory.edu}
\date{}
\hypersetup{pdftitle={Max-sum matchings and intersecting homothets in the plane},
  pdfauthor={Parker Carrus, Griffin Johnston, Olimjoni Pirahmad, Alexander Polyanskii},
  pdfkeywords={diametral ball, Hamiltonian cycle, homothet, max-sum matching, triangle, Tverberg graph}}
\begin{document}

\begin{abstract}
In a normed plane, the \emph{diametral ball} of a segment is the
closed ball centered at its midpoint with radius equal to half
its length. We prove that if a perfect matching of a finite point
set has maximum total length, then the diametral balls of its
edges have a common point.

Fix a triangle $T$ and measure lengths in the norm with unit ball
$(T-T)/2$. For every perfect matching of maximum total length,
one can choose either $T$ or $-T$ so that the smallest positive
homothets of the chosen triangle containing the respective edges
have a common point.

We also introduce a directed distance associated with $T$.
For this distance we prove the analogous result for red-blue
perfect matchings and directed Hamiltonian cycles of maximum
total length, allowing the choice between $T$ and $-T$ to
depend on the edge.
\end{abstract}
\maketitle

\section{Introduction}

Given an even number of points in the plane, join them in pairs
so that the sum of the lengths of the resulting segments is as
large as possible. Do the closed disks with these segments as
diameters have a common point?

Following Sober\'on and Tang~\cite{ST}, we call a geometric graph
$G$ a \emph{Tverberg graph} if
\[
 \bigcap_{ab\in E(G)} B(ab)\ne\varnothing,
\]
where $B(ab)$ is the closed Euclidean ball with diameter $[a,b]$.
For a perfect matching, this is a variant of Tverberg's problem
in which we partition a point set into pairs and replace the
convex hull of each pair by its diametral ball.

We call a finite set of even cardinality an \emph{even set}.
Every even set in the plane admits a perfect matching that is
a Tverberg graph. This follows from an observation of Fekete and
Meijer~\cite{FM}, also obtained by Dumitrescu, Pach, and
T\'oth~\cite[Lemma~2]{DPT}. For details, see~\cite[Section~4.2]{P}.

The opening question asks whether every perfect matching of
maximum total length has this property. More generally, given
weights on the pairs of points of a set $S$, we call a perfect
matching of $S$ a \emph{max-sum matching} if it maximizes the
sum of the weights of its edges.

Bereg et al.~\cite[Theorem~3.14]{B} proved that for Euclidean
edge lengths every max-sum matching in the plane is a Tverberg
graph. Barabanshchikova and the fourth author~\cite[Theorem~2]{BP}
showed that for distinct points even the open diametral disks
have a common point. Spanning trees of maximum total length
are also Tverberg graphs, as shown by Abu-Affash, Carmi, and
Maman~\cite{ACM} in the plane and by Barabanshchikova and the
fourth author~\cite[Theorem~1]{BP} in every dimension.
For a survey, see~\cite[Section~4]{P}.

The disk with diameter $[a,b]$ admits two natural descriptions.
Its center is the midpoint of $[a,b]$ and its radius is half the
distance between $a$ and $b$. It is also the smallest disk containing
$a$ and $b$. The first description extends to any normed plane.
The second suggests replacing disks by homothets of a fixed
convex body.

\subsection{Diametral balls in a normed plane}\label{sec:normintro}
Let $K$ be a convex body in the plane centrally symmetric about the
origin. Write $\norm{\cdot}_K$ for the norm with unit ball $K$.
The \emph{diametral ball} of an edge $ab$ is
\[
 K(ab)=\frac{a+b}{2}+\frac{\norm{a-b}_K}{2}K.
\]
Following~\cite{PPV}, we call a geometric graph a \emph{$K$-Tverberg
graph} if the diametral balls of its edges have a common point.
We call a perfect matching that maximizes the sum of the lengths
$\norm{a-b}_K$ of its edges a \emph{max-sum matching for $K$}.

Vasilevskii and the third and fourth authors~\cite[Section~9.3]{PPV}
asked whether every even set in a normed space with unit ball $K$
admits a perfect matching that is a $K$-Tverberg graph and whether
every max-sum matching for $K$ has this property. See
also~\cite[Open Problem~32]{P}.

For the maximum norm, both assertions follow in every dimension
from the argument of Barabanshchikova, Ivanov, and the fourth
author~\cite[Section~6]{BIP}. In the
plane one can also use the results of Tamir and
Mitchell~\cite[Theorem~8]{TM} and Fekete and
Meijer~\cite[Proposition~1]{FM}.

Using ChatGPT, Arseniy Akopyan~\cite{Ak} answered the first
question in the affirmative for every normed plane. The following
theorem gives an affirmative answer to the second question as well.

\begin{theorem}\label{thm:sym}
Let $K\subset\RR^2$ be a convex body centrally symmetric about the
origin, and let $\M$ be a max-sum matching for $K$ on an even set
$S\subset\RR^2$. Then
\[
 \bigcap_{ab\in\M} K(ab)\ne\varnothing.
\]
\end{theorem}


\subsection{Homothets of a triangle}
Let $K$ be a planar convex body. We call a homothet $u+rK$, $r\ne0$,
\emph{positive} or \emph{negative} according to the sign of $r$.
To determine the smallest positive coefficient $r$ for which
a translate of $rK$ contains two distinct points $a,b$, put
$\bar K=(K-K)/2$. Since $\bar K$ is centrally symmetric about
the origin, it is the unit ball of a norm. We have
\begin{equation}\label{eq:coefficient}
 \min\{r>0:a,b\in u+rK\text{ for some }u\in\RR^2\}
 =\frac12\norm{a-b}_{\bar K},
\end{equation}
since $a$ and $b$ lie in a common translate of $rK$ if and only
if $a-b\in r(K-K)=2r\bar K$.

Accordingly, we call a perfect matching maximizing the sum of
the weights $\norm{a-b}_{\bar K}$ a \emph{max-sum matching for $K$}.
Equivalently, it maximizes the sum of the smallest positive
coefficients in~\eqref{eq:coefficient}. For $K=-K$ we have
$\bar K=K$, in agreement with Section~\ref{sec:normintro}.

For a triangle $T$ and distinct points $a,b$, put
$r=\frac12\norm{a-b}_{\bar T}$.
Denote by $T_+(ab)$ and $T_-(ab)$ the translates of $rT$ and
$-rT$, respectively, containing $a$ and $b$. We prove in
Section~\ref{sec:tri} that $T_+(ab)$ is unique. Reflection
in the midpoint of $[a,b]$ interchanges the two triangles,
so $T_-(ab)$ is unique as well.

\begin{theorem}\label{thm:tri}
Let $T$ be a triangle and let $\M$ be a max-sum matching for $T$
on an even set $S\subset\RR^2$. There is a sign
$\varepsilon\in\{+,-\}$ such that
\[
 \bigcap_{ab\in\M} T_\varepsilon(ab)\ne\varnothing.
\]
\end{theorem}


\subsection{Red-blue matchings and Hamiltonian cycles}
Color $n$ of $2n$ distinct points red and the others blue.
We call a perfect matching
\emph{red-blue} if every edge joins points of different colors.
A \emph{red-blue max-sum matching} maximizes the total weight
among all such matchings.

For Euclidean edge lengths, a red-blue max-sum matching in the
plane need not be a Tverberg graph~\cite{B}. Huemer,
P\'erez-Lantero, Seara, and Silveira~\cite{H} proved that
maximizing the sum of the \emph{squares} of the edge lengths
guarantees a Tverberg graph. See also~\cite{CP}. Vasilevskii and
the third and fourth authors~\cite{PPV} extended this result to
every Euclidean dimension. Barabanshchikova, Ivanov, and the
fourth author~\cite{BIP} generalized it to any number of color
classes of equal size, replacing pairs by sets containing one
point of each color and diametral balls by balls centered at
the centroids of these sets.

Now fix a triangle $T$. In Theorem~\ref{thm:tri} the same sign
works for all edges of the matching. For red-blue matchings we
allow the sign to depend on the edge $ab$. Thus we seek a common
point of the sets $T_+(ab)\cup T_-(ab)$.

\begin{theorem}\label{thm:matching-existence}
Let $S$ be a set of $2n$ distinct points in the plane, $n\ge1$,
of which $n$ are red and $n$ are blue. There is a red-blue
perfect matching $\M$ of $S$ such that
\[
 \bigcap_{ab\in\M}\bigl(T_+(ab)\cup T_-(ab)\bigr)\ne\varnothing.
\]
\end{theorem}

Sober\'on and Tang~\cite{ST} proved that for every odd $n\ge3$,
any set of $n$ points in the Euclidean plane admits a Hamiltonian
cycle whose diametral disks have a common point. Vasilevskii and
the third and fourth authors~\cite[Theorem~1.1]{PPV} removed the
parity restriction. We prove the following analogue for triangles.

\begin{theorem}\label{thm:cycle-existence}
Every set of $n\ge3$ points in the plane admits a Hamiltonian
cycle $C$ such that
\[
 \bigcap_{ab\in E(C)}\bigl(T_+(ab)\cup T_-(ab)\bigr)\ne\varnothing.
\]
\end{theorem}

In fact, we introduce a directed distance $d_T$ for which every
red-blue max-sum matching satisfies the conclusion of
Theorem~\ref{thm:matching-existence} and every max-sum directed
Hamiltonian cycle satisfies that of Theorem~\ref{thm:cycle-existence}.
In a red-blue matching we direct each edge from red to blue.

\smallskip
\noindent\emph{Organization of the paper.}
In Section~\ref{sec:weights} we prove the \emph{radii lemma}
(Lemma~\ref{lem:weights}). Given a max-sum matching in a normed
plane with unit ball $K$, it assigns a radius $r_x$ to each point
$x$ so that
$r_x+r_y\ge\norm{x-y}_K$ for all $x,y$, with equality for every
matched pair. We use this lemma in Sections~\ref{sec:sym}
and~\ref{sec:tri} to prove Theorems~\ref{thm:sym} and~\ref{thm:tri},
respectively. In Section~\ref{sec:directed} we introduce the directed
distance $d_T$ and prove a red-blue analogue of the radii lemma.
We apply it in Section~\ref{sec:applications} to prove stronger
forms of Theorems~\ref{thm:matching-existence} and~\ref{thm:cycle-existence}.

\section{A lemma on max-sum matchings}\label{sec:weights}

In Sections~\ref{sec:weights} and~\ref{sec:sym}, we write
$\norm{\cdot}$ for the norm with unit ball $K=-K$. The following
lemma will be used twice, first for $K$ in Theorem~\ref{thm:sym}
and then for the hexagon $T-T$ in Theorem~\ref{thm:tri}.

\begin{lemma}[Radii lemma]\label{lem:weights}
Let $\M$ be a max-sum matching for $K$ on an even set $S\subset\RR^2$.
There are nonnegative numbers $r_x$, $x\in S$, such that
\begin{equation}\label{eq:weights}
 r_x+r_y\ge \norm{x-y}\qquad\text{for all }x,y\in S,
\end{equation}
with equality for every $xy\in\M$.
\end{lemma}

This lemma can be deduced from a more general result of
Tamir and \mbox{Mitchell}~\cite[Theorem~13 and Remark~14]{TM}.
Serdyukov~\cite[Theorem~4]{Ser} proved a closely related result.
For an even set $S$ in a normed plane, the maximum of
$\sum_{x\in S}\norm{x-\pi(x)}$ over all permutations $\pi$ of $S$
is twice the weight of a max-sum matching for $K$ on $S$.
For completeness, we give a direct proof of the lemma.

\begin{figure}[htbp]
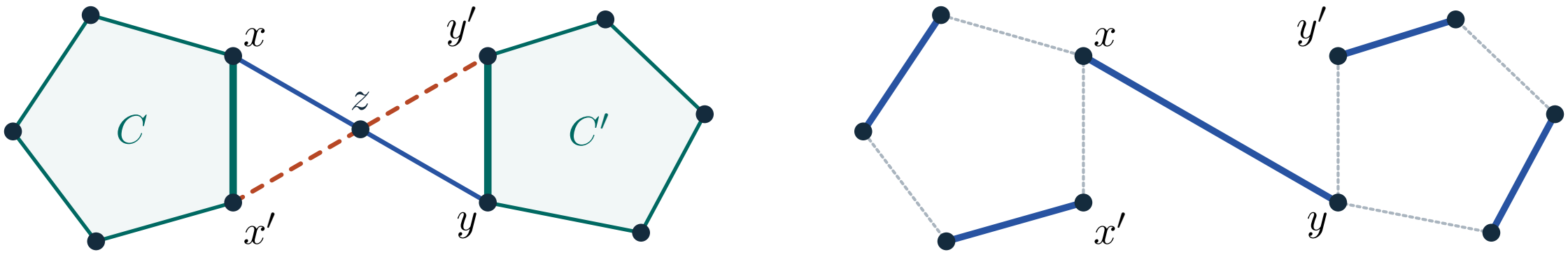

 \centering
 \oddcycles
 \caption{The last step in the proof of Lemma~\ref{lem:weights}.}
 \label{fig:odd}
\end{figure}

\begin{proof}[Proof of Lemma~\ref{lem:weights}]
Let us minimize $\sum_{x\in S}r_x$ subject to~\eqref{eq:weights}.
Taking $x=y$ gives $r_x\ge0$. Put $R_x=\max_{y\in S}\norm{x-y}$.
The choice $r_x=R_x$ for all $x\in S$ is feasible. Moreover, if
$r_x>R_x$, we can decrease $r_x$ to $R_x$ without violating any of
the inequalities in~\eqref{eq:weights}. Thus we may restrict ourselves
to the closed set of feasible choices with $0\le r_x\le R_x$, and a
minimum exists by compactness. Fix a minimizing family $(r_x)_{x\in S}$.

For $x,y\in S$, we say that $x$ and $y$ are \emph{in contact} if
equality holds in~\eqref{eq:weights}. In particular, $x$ is in contact
with itself if and only if $r_x=0$. For every perfect matching $\M'$ of $S$,
\[
 \sum_{xy\in\M'}\norm{x-y}\le\sum_{xy\in\M'}(r_x+r_y)=\sum_{x\in S}r_x.
\]
It suffices to find one perfect matching in which the endpoints of
every edge are in contact. Indeed, such a matching attains the upper
bound $\sum_{x\in S}r_x$. Since $\M$ is a max-sum matching for $K$,
it also attains this bound, so equality holds in~\eqref{eq:weights} on each
edge of $\M$.

\smallskip
We first look for a permutation $\pi$ of $S$ such that $x$ and
$\pi(x)$ are in contact for every $x\in S$. To this end, consider
the relation
\[
 \mathcal R=\{(x,y)\in S\times S:r_x+r_y=\norm{x-y}\}.
\]
For $U\subseteq S$, let $N(U)$ be the set of all $y\in S$ for which
$(x,y)\in\mathcal R$ for some $x\in U$. By Hall's theorem, such a
permutation exists if $|N(U)|\ge |U|$ for every $U\subseteq S$.

Fix $U\subseteq S$ and put
\[
 A=U\setminus N(U)\qquad\text{and}\qquad B=N(U)\setminus U.
\]
We claim that $N(A)\subseteq B$. Indeed, suppose that $x\in A$ and
$(x,y)\in\mathcal R$. Since $x\in U$, we have $y\in N(U)$. On the
other hand, $y\in U$ would imply $x\in N(U)$ by the symmetry of
$\mathcal R$, contrary to $x\in A$. Thus $y\in B$. In particular,
no point of $A$ is in contact with itself, so $r_x>0$ for all $x\in A$.

Decrease the radii on $A$ by $\delta>0$ and increase those on $B$ by
$\delta$. Leave all other radii, including those on $U\cap N(U)$,
unchanged. Since $N(A)\subseteq B$, whenever one radius in an equality
in~\eqref{eq:weights} decreases, the other increases by the same
amount. The finitely many strict inequalities remain valid for
sufficiently small $\delta$. By the minimality of $\sum_{x\in S}r_x$,
we obtain
\[
 0\le\delta(|B|-|A|)=\delta\bigl(|N(U)|-|U|\bigr).
\]
This verifies Hall's condition.

\smallskip
Fix a permutation $\pi$ given by Hall's theorem. Let $G$ be the simple
graph on $S$ in which we join $x$ to $\pi(x)$ whenever $\pi(x)\ne x$.
The cycles of $\pi$ give the connected components of $G$. A fixed point
gives an isolated vertex, a transposition gives a single edge, and a
cycle of length at least three gives a cycle of the same length.

Every edge of $G$ joins two points in contact. Take all isolated edges
of $G$ and alternate edges of each even cycle. Each remaining component
is either an isolated vertex or an odd cycle. Since $|S|$ is even, the
number of these components is even. Pair them arbitrarily and consider
one pair $C,C'$. It suffices to find $x\in C$ and $y\in C'$ in contact.
Indeed, we can then match $x$ with $y$ and delete them from their
respective components. Each nonempty remainder is a path on an even
number of vertices, which we can match in consecutive pairs.

Suppose first that $C$ consists of a single vertex $x$. Then
$\pi(x)=x$, so $r_x=0$. Take any $y\in C'$ and put $z=\pi(y)$.
Since $y$ and $z$ are in contact, we have
\[
 r_y+r_z=\norm{y-z}\le\norm{y-x}+\norm{x-z}\le r_y+r_z,
\]
where the last inequality follows from~\eqref{eq:weights} and $r_x=0$.
Thus $\norm{y-x}=r_y$, so $x$ and $y$ are in contact.

We may now assume that both $C$ and $C'$ are odd cycles.
Draw their edges as straight line segments. We use the following
observation of Tamir and \mbox{Mitchell}~\cite[Lemma~11]{TM}.

\begin{claim}\label{cl:odd}
There are edges $xx'$ of $C$ and $yy'$ of $C'$ whose endpoints can
be labeled so that $[x,y]$ and $[x',y']$ intersect.
\end{claim}

Let us first finish the proof of the lemma assuming Claim~\ref{cl:odd}.
Take $z\in[x,y]\cap[x',y']$, as in Figure~\ref{fig:odd}. Since $x,x'$ are
in contact, as are $y,y'$, we have
\begin{align*}
 r_x+r_{x'}+r_y+r_{y'}&=\norm{x-x'}+\norm{y-y'}\\
 &\le \norm{x-z}+\norm{x'-z}+\norm{y-z}+\norm{y'-z}\\
 &=\norm{x-y}+\norm{x'-y'}\\
 &\le r_x+r_{x'}+r_y+r_{y'}.
\end{align*}
The first inequality follows from the triangle inequality and the
second equality from the choice of $z$. Thus equality holds throughout.
In particular, $\norm{x-y}=r_x+r_y$, as required.
\end{proof}

\begin{proof}[Proof of Claim~\ref{cl:odd}]
We may assume that no three vertices are collinear. The general case
follows by approximation.

Let $x_1,\ldots,x_m$ and $y_1,\ldots,y_n$ be the vertices of $C$ and
$C'$, respectively, listed in cyclic order. We take the indices of
the $x_i$ modulo $m$ and those of the $y_j$ modulo $n$.

Suppose, to the contrary, that the claim is false. For each pair of
edges $x_ix_{i+1}$ of $C$ and $y_jy_{j+1}$ of $C'$, consider the
quadrilateral
\[
 Q_{ij}=x_i y_j x_{i+1} y_{j+1}.
\]
The two chosen edges are its diagonals. The two ways of pairing
their endpoints across the cycles give the two pairs of opposite
sides of $Q_{ij}$. By our assumption, neither pair of opposite
sides intersects. Thus $Q_{ij}$ is simple.

Put $\varepsilon_{ij}=1$ if we traverse $Q_{ij}$ counterclockwise
in the indicated order and $\varepsilon_{ij}=-1$ otherwise. We show
that
\begin{equation}\label{eq:signs}
 \sum_{i=1}^m\sum_{j=1}^n\varepsilon_{ij}=0.
\end{equation}
This will give a contradiction, since $mn$ is odd and each summand
is either $1$ or $-1$.

For three noncollinear points $a,b,c$, denote by $\varphi(a,b,c)$
the oriented angle in $(-\pi,\pi)$ from the vector $b-a$ to the
vector $c-b$, with counterclockwise angles taken as positive.
Thus, if $a,b,c$ are consecutive vertices of a polygon in the
order of traversal, then $\varphi(a,b,c)$ is its oriented exterior
angle at $b$. Reversing the order of traversal gives
\[
 \varphi(a,b,c)=-\varphi(c,b,a).
\]

We use the standard fact that the oriented exterior angles of a
simple polygon sum to $2\pi$ if we traverse it counterclockwise
and to $-2\pi$ otherwise. Applying this fact to $Q_{ij}$ and
using the preceding identity for the last two angles, we obtain
\begin{align*}
 2\pi\varepsilon_{ij}
 & = \varphi(x_i,y_j,x_{i+1})
     +\varphi(y_j,x_{i+1},y_{j+1})\\
 &\quad +\varphi(x_{i+1},y_{j+1},x_i)
     +\varphi(y_{j+1},x_i,y_j)\\
 & = \varphi(x_i,y_j,x_{i+1})
     -\varphi(x_i,y_{j+1},x_{i+1})\\
 &\quad +\varphi(y_j,x_{i+1},y_{j+1})
     -\varphi(y_j,x_i,y_{j+1}).
\end{align*}
For each fixed $i$, the first two terms in the last expression
telescope as we sum over $j$, since $y_{n+1}=y_1$. Similarly,
for each fixed $j$, the last two terms telescope as we sum over
$i$, since $x_{m+1}=x_1$. Summing over $i,j$ and dividing by $2\pi$,
we obtain~\eqref{eq:signs}, a contradiction.
\end{proof}

\begin{remark}\label{rem:radii}
The same radii $r_x$, $x\in S$, give equality in~\eqref{eq:weights}
on every edge of every max-sum matching for $K$ on $S$. Indeed,
for any such matching $\M'$ we have
\[
 \sum_{xy\in\M'}\norm{x-y}=\sum_{x\in S}r_x
 =\sum_{xy\in\M'}(r_x+r_y).
\]
Since $\norm{x-y}\le r_x+r_y$ for each edge, equality holds for
each of them.
\end{remark}

\section{Centrally symmetric convex bodies}\label{sec:sym}

\begin{proof}[Proof of Theorem~\ref{thm:sym}]
Let $\M$ be a max-sum matching for $K$ on $S$. Choose radii
$r_x$, $x\in S$, as in Lemma~\ref{lem:weights} and put $K_x=x+r_xK$.
By~\eqref{eq:weights}, the balls $K_x$ intersect pairwise.

Recall that $K(ab)$ is the ball with center $(a+b)/2$ and radius
$\norm{a-b}/2$. For $ab\in\M$, we have $\norm{a-b}=r_a+r_b$. Hence
\[
 K(ab)=\frac{a+b}{2}+\frac{r_a+r_b}{2}K=\frac{K_a+K_b}{2}.
\]
In other words, $K(ab)$ consists of the midpoints of segments with
one endpoint in $K_a$ and the other in $K_b$. If the balls $K_x$
have a common point $o$, we can take both endpoints to be $o$.
Then $o\in K(ab)$ for every $ab\in\M$, as desired.

Otherwise, let $K_o=o+r_oK$ be a ball of smallest radius meeting
every $K_x$, $x\in S$. Such a ball exists by compactness. Since each
$K_x$ meets all the others, $0<r_o\le r_x$ for every $x\in S$.

Take $o$ as the origin. We show that $o\in K(ab)$ for every
$ab\in\M$. For each $x\in S$, put
\[
 K_x^+=x+(r_x+r_o)K \qquad\text{and}\qquad K_x^-=x+(r_x-r_o)K.
\]
A point $p$ belongs to $K_x^+$ if and only if the ball $p+r_oK$
meets $K_x$. In particular, $o$ belongs to every $K_x^+$.

\begin{claim}\label{cl:center}
The only point common to all the balls $K_x^+$ is $o$.
\end{claim}

Let us first finish the proof assuming Claim~\ref{cl:center}. Fix an edge
$ab\in\M$. We seek a line $\ell$ through $o$ such that the
interval $\ell\cap K(ab)$ meets every $K_x^+$.

Indeed, the intervals $\ell\cap K_x^+$ all contain $o$. If each of
them meets $\ell\cap K(ab)$, then these intervals, together with
$\ell\cap K(ab)$, intersect pairwise. By Helly's theorem on the line
$\ell$, they have a common point. By Claim~\ref{cl:center}, this point can only
be $o$. Thus $o\in K(ab)$.

To choose $\ell$, recall that the set of midpoints depends on the
radii only through their sum. Thus
\begin{equation}\label{eq:midpointballs}
 K(ab)=\frac{K_a+K_b}{2}=\frac{K_a^-+K_b^+}{2}=\frac{K_a^++K_b^-}{2}.
\end{equation}
Moreover, $K_x^+$ meets both $K_a^-$ and $K_b^-$ for every $x\in S$.
Indeed, by Lemma~\ref{lem:weights}, we have
$\norm{x-a}\le r_x+r_a=(r_x+r_o)+(r_a-r_o)$, and similarly for $b$.

We can choose a line $\ell$ through $o$ separating $K_a^-$ and $K_b^-$.
Indeed, since $K_a$ and $K_b$ touch, there is a common tangent $\ell'$
separating them. The ball $K_o$ meets both $K_a$ and $K_b$ and hence
meets $\ell'$ at some point $v$, as in Figure~\ref{fig:sections}(A).
Since $v\in r_oK$, we have
\[
 K_a^-+v\subseteq K_a^-+r_oK=K_a
 \qquad\text{and}\qquad K_b^-+v\subseteq K_b^-+r_oK=K_b.
\]
Thus $\ell'$ separates $K_a^-+v$ and $K_b^-+v$. Translating by $-v$,
we obtain a line $\ell=\ell'-v$ through $o$ separating $K_a^-$ and $K_b^-$.

\begin{figure}[htbp]
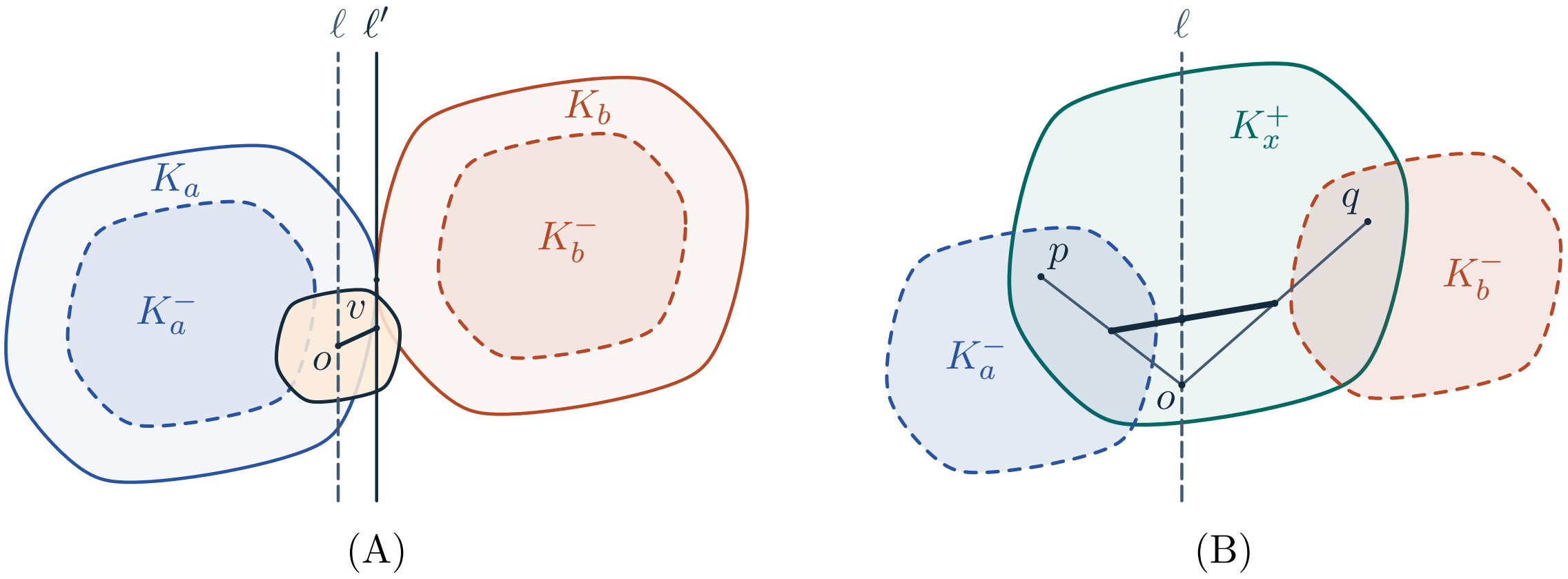

 \centering
 \begin{minipage}[b]{.49\linewidth}
  \centering
  \separatingline\par\smallskip
  {\small (A)}
 \end{minipage}\hfill
 \begin{minipage}[b]{.49\linewidth}
  \centering
  \midpointsection\par\smallskip
  {\small (B)}
 \end{minipage}
 \caption{(A) Translating $\ell'$ by $-v$ gives the separating line
 $\ell$. (B) The segment joining the midpoints of $[o,p]$ and $[o,q]$
 meets $\ell$ at a point of $K_x^+$.}
 \label{fig:sections}
\end{figure}

Now fix $x\in S$ and choose
\[
 p\in K_a^-\cap K_x^+ \qquad\text{and}\qquad q\in K_b^-\cap K_x^+.
\]
Since $p\in K_a^-$ and $o\in K_b^+$, the midpoint of $[o,p]$ belongs
to $K(ab)$ by~\eqref{eq:midpointballs}. Similarly, the midpoint of
$[o,q]$ belongs to $K(ab)$. Both midpoints lie in $K_x^+$ by convexity.
Finally, $p$ and $q$ lie in opposite closed half-planes bounded by $\ell$.
Since $o\in\ell$, so do the two midpoints. Thus the segment joining
them meets $\ell$ at a point of $K(ab)\cap K_x^+$, as in
Figure~\ref{fig:sections}(B).
\end{proof}

\begin{proof}[Proof of Claim~\ref{cl:center}]
First observe that the balls $K_x^+$ have no common interior point.
Indeed, if $z$ were such a point, we would have
$\norm{z-x}<r_x+r_o$ for every $x\in S$. Since $S$ is finite, we
could replace $r_o$ by a slightly smaller $r>0$ in all these
inequalities. Then $z+rK$ would meet every $K_x$, contrary to the
choice of $r_o$.

Suppose that two distinct points $u,v$ belong to every $K_x^+$.
Let $z$ be the midpoint of $[u,v]$ and let $m$ be the line through
$u$ and $v$. By the preceding observation, $z$ lies on the boundary
of at least one of the balls $K_x^+$.

For each such ball, $m$ is a supporting line. Indeed, a supporting
line at $z$ must contain both $u$ and $v$, since they lie in the same
closed half-plane and their midpoint lies on the line. Moreover, all
these balls lie on the same side of $m$. Otherwise, two of them,
say $K_x^+$ and $K_y^+$, would have disjoint interiors. This is
impossible, since any point of $K_x\cap K_y$ lies in the interior
of both $K_x^+$ and $K_y^+$ by $r_o>0$.

Move $z$ a sufficiently small distance perpendicular to $m$ into
this half-plane. For each ball $K_x^+$ supported by $m$, the new point
lies in the interior of the triangle with vertices $u,v,x$ and hence
in the interior of $K_x^+$. For all the remaining balls, $z$ was
already an interior point. Thus we obtain a common interior point for all $K_x^+$,
a contradiction.
\end{proof}

\begin{remark}\label{rem:common}
By Remark~\ref{rem:radii}, we may choose the radii independently of
$\M$. Since the choice of $o$ depends only on the balls $K_x$, the
same point belongs to the diametral balls of every max-sum
matching for $K$ on $S$.
\end{remark}

\section{Max-sum matchings for a triangle}\label{sec:tri}

We first choose coordinates in which the norm with unit ball
$\bar T=(T-T)/2$ is a multiple of the maximum norm. Since
invertible affine maps preserve the coefficients of homothets,
we may work in the plane
\[
 V=\{x\in\RR^3:x_1+x_2+x_3=0\}
 \quad\text{and take}\quad
 T=\{x\in V:x_i\ge-1/3\text{ for all }i\}.
\]
We equip the ambient space $\RR^3$ with the maximum norm
$\norm{x}_\infty=\max_i|x_i|$ and use its restriction to $V$.

\begin{figure}[htbp]
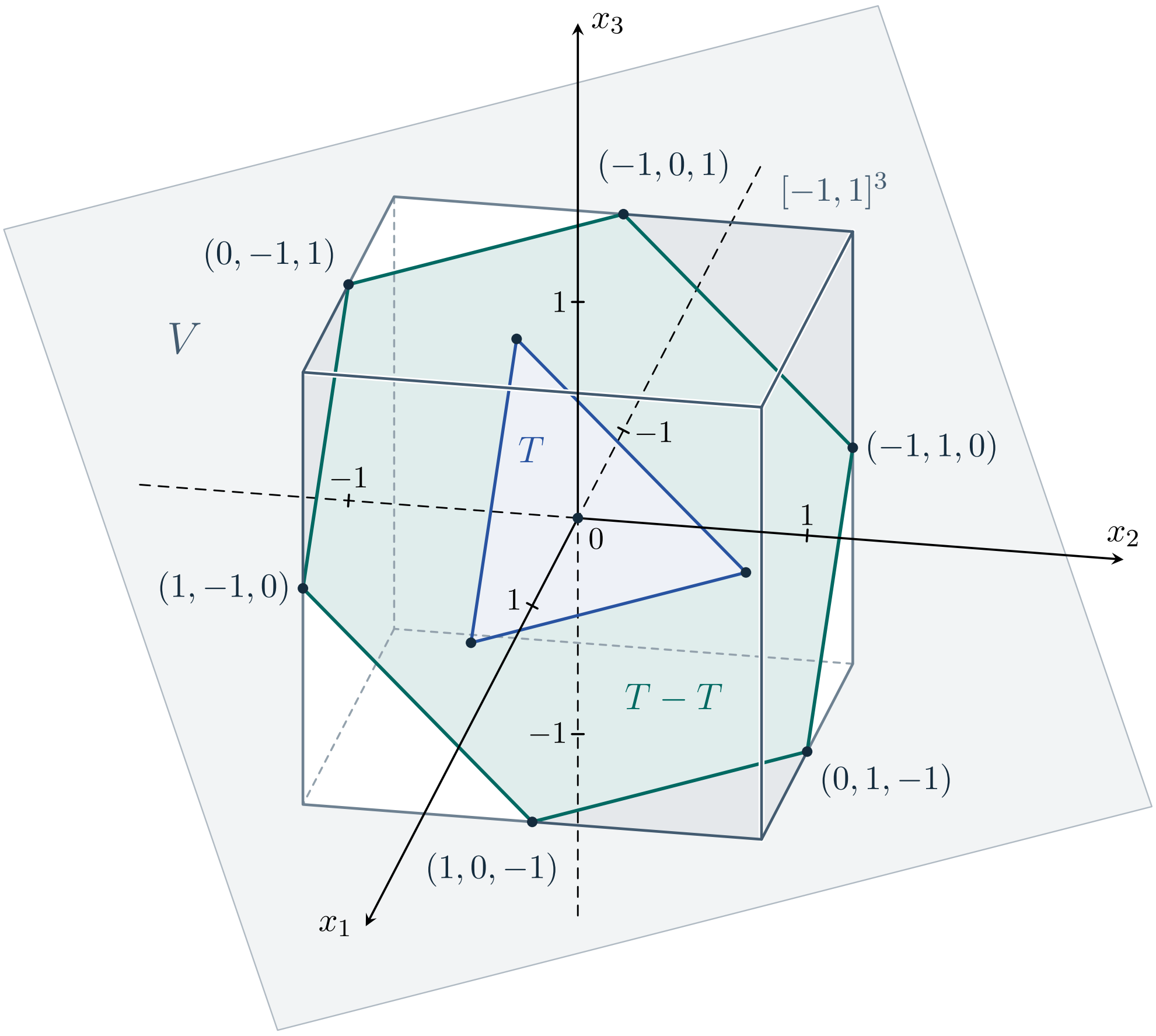

 \centering
 \planehexagon
 \caption{The six vertices of the section $V\cap[-1,1]^3$ are
 the differences of distinct vertices of $T$.}
 \label{fig:plane-hexagon}
\end{figure}

The section of the cube $[-1,1]^3$ by $V$ is precisely $T-T$,
as shown in Figure~\ref{fig:plane-hexagon}. Indeed, each vertex
of the section lies on an edge of the cube, so two of its
coordinates are equal to $1$ or $-1$. They must have opposite
signs, since the three coordinates sum to zero. Thus the vertices
of the section are the six permutations of $(1,-1,0)$. These are
also the six differences of distinct vertices of $T$, and their
convex hull is $T-T$. Since $\bar T=(T-T)/2$, we obtain
\begin{equation}\label{eq:trinorm}
 \frac12\norm{a-b}_{\bar T}=\norm{a-b}_\infty
 \qquad\text{for all }a,b\in V.
\end{equation}

Let us now determine $T_+(ab)$ for distinct $a,b\in V$. For
$z\in V$ and $r>0$, we have
\[
 z+rT=\{x\in V:x_i\ge z_i-r/3\text{ for all }i\}.
\]
The three lower bounds sum to $-r$. Conversely, any three lower
bounds with sum $-r$ determine a translate of $rT$, since adding
$r/3$ to each of them gives the coordinates of $z\in V$.
If $z+rT$ contains $a$ and $b$, then
\[
 z_i-r/3\le\min\{a_i,b_i\}\qquad\text{for each }i.
\]
To minimize $r$, we must maximize the sum of the three lower
bounds. Since $a\ne b$ and both coordinate sums are zero, we have
$b_i<a_i$ for some $i$. Thus $\sum_i\min\{a_i,b_i\}<0$, so we can
attain equality in all three inequalities at once. This is the
unique maximizing choice. Hence
\begin{equation}\label{eq:tri}
 T_+(ab)=\{x\in V:x_i\ge\min\{a_i,b_i\}\text{ for all }i\}.
\end{equation}
In particular, each side of $T_+(ab)$ contains at least one of
$a,b$. By reflection, $T_-(ab)$ is given by the inequalities
$x_i\le\max\{a_i,b_i\}$.

\begin{proof}[Proof of Theorem~\ref{thm:tri}]
By~\eqref{eq:trinorm}, replacing $\norm{a-b}_{\bar T}$ by
$\norm{a-b}_\infty$ divides every edge weight by two. Thus $\M$
is a max-sum matching for the hexagon $T-T$. Apply
Lemma~\ref{lem:weights} with $K=T-T$ to obtain radii $r_x$, $x\in S$.

We now work in the ambient space $\RR^3$ with the maximum norm.
We first find a common point of the cubes $x+[-r_x,r_x]^3$,
$x\in S$. Indeed, fix a coordinate $i$. By~\eqref{eq:weights},
\[
 |x_i-y_i|\le\norm{x-y}_\infty\le r_x+r_y
 \qquad\text{for all }x,y\in S.
\]
Thus the intervals $[x_i-r_x,x_i+r_x]$, $x\in S$, intersect
pairwise. By Helly's theorem on the line, they have a common
point $c_i$. It follows that $c=(c_1,c_2,c_3)$ belongs to every
cube.

The point $c$ need not lie in $V$. Let $o$ be its orthogonal
projection onto $V$. Translating
$S$ and $c$ by $-o$, we may assume that $o$ is the origin and
$c=(h,h,h)$ for some $h\in\RR$. Reflecting $S$ and $c$ in the
origin preserves all distances and interchanges positive and
negative homothets of $T$. We may therefore assume that $h\ge0$.

We show that $o\in T_+(ab)$ for every $ab\in\M$. Fix such an
edge. By interchanging $a,b$ and permuting the coordinates if
necessary, we may assume that $a_1-b_1=\norm{a-b}_\infty$.
Since $c=(h,h,h)$ belongs to both cubes, we have
\[
 h-r_a\le a_i\le h+r_a\qquad\text{and}\qquad
 h-r_b\le b_i\le h+r_b
\]
for every $i$. By Lemma~\ref{lem:weights},
\[
 r_a+r_b=a_1-b_1\le (h+r_a)-(h-r_b)=r_a+r_b.
\]
Thus $a_1=h+r_a$ and $b_1=h-r_b$. In particular, $b_i\ge b_1$
for all $i$, so $b_1\le0$ since the coordinates of $b$ sum to zero.
Also,
\[
 a_2=-a_1-a_3\le -(h+r_a)-(h-r_a)=-2h\le0,
\]
and similarly $a_3\le0$. Hence $\min\{a_i,b_i\}\le0$ for every
$i$, which gives $o\in T_+(ab)$ by~\eqref{eq:tri}.
\end{proof}

\begin{remark}
By Remark~\ref{rem:radii}, we can choose the same cubes for all
max-sum matchings for $T$ on $S$. Fixing a common point $c$ of the
cubes gives the same projection $o$ and the same sign for all these
matchings.
\end{remark}

\section{A directed distance for a triangle}\label{sec:directed}

Recall that in Lemma~\ref{lem:weights} we assigned a radius
$r_x$ to each point $x$ so that $\norm{a-b}_K\le r_a+r_b$ for
every pair $a,b$, with equality on every edge of a max-sum
matching for $K$. We shall use the same idea for directed edges.
For an edge $a\to b$, the roles of $r_a$ and $r_b$ will be played
by $d_T(a,p)$ and $d_T(p,b)$, where $d_T$ is a directed distance
associated with $T$ and $p$ is a point to be chosen.

For every $p$ we shall have $d_T(a,b)\le d_T(a,p)+d_T(p,b)$.
For distinct $a,b$, equality will imply $p\in T_+(ab)\cup T_-(ab)$.
Thus we seek a single point $p$ giving equality on all edges.
We shall find such a point for red-blue max-sum matchings and
then use the same lemma for Hamiltonian cycles.

\subsection{The directed distance}\label{sec:definition}
Fix a cyclic order of the vertices of $T$ and let $u_1,u_2,u_3$
be the successive side vectors, as in Figure~\ref{fig:directed}.
For points $a,b$ in the plane, define the \emph{directed distance}
from $a$ to $b$ by
\begin{equation}\label{eq:directed}
 d_T(a,b)=\frac13\min\bigl\{t_1+t_2+t_3:
 b-a=t_1u_1+t_2u_2+t_3u_3,\ t_1,t_2,t_3\ge0\bigr\}.
\end{equation}

Since $u_1,u_2$ form a basis, we can write $b-a=\sum_i s_i u_i$
with real coefficients $s_i$. As $u_1+u_2+u_3=0$, all other
representations are obtained by adding the same number
$\lambda$ to each $s_i$. Indeed, substituting $u_3=-u_1-u_2$
and comparing the coefficients of $u_1$ and $u_2$, we obtain
\begin{equation}\label{eq:representations}
 \sum_{i=1}^3 s_i u_i=\sum_{i=1}^3 t_i u_i
 \quad\Longleftrightarrow\quad
 t_1-s_1=t_2-s_2=t_3-s_3.
\end{equation}
The coefficients $s_i+\lambda$ are all nonnegative if and only
if $\lambda\ge-\min_i s_i$. Since their sum is strictly increasing
in $\lambda$, the minimum is attained only for
$\lambda=-\min_i s_i$. Thus a nonnegative triple is minimizing
if and only if at least one of its entries is zero. Denoting the
entries of the unique minimizing triple by $t_i(a,b)$, we have
\begin{equation}\label{eq:shift}
 t_i(a,b)=s_i-\min_j s_j,\qquad
 d_T(a,b)=\frac{s_1+s_2+s_3}{3}-\min_j s_j.
\end{equation}
For example, $d_T(0,u_1)=1/3$ and $d_T(u_1,0)=2/3$, since
$-u_1=u_2+u_3$.

As in Section~\ref{sec:tri}, we may work in $V$ with the triangle
$T$ defined there. Indeed, invertible affine maps preserve the
coefficients in~\eqref{eq:directed} and those of homothets.
Number the coordinates so that
\[
 u_1=(-1,1,0),\qquad u_2=(0,-1,1),\qquad u_3=(1,0,-1).
\]

\begin{remark}\label{rem:roundtrip}
The factor $1/3$ in~\eqref{eq:directed} is chosen so that
\begin{equation}\label{eq:roundtrip}
 d_T(a,b)+d_T(b,a)=\frac12\norm{a-b}_{\bar T}.
\end{equation}
Indeed, write $b-a=\sum_i s_i u_i$. Applying~\eqref{eq:shift}
to the coefficients $s_i$ and $-s_i$ and adding, we obtain
\[
 d_T(a,b)+d_T(b,a)=\max_i s_i-\min_i s_i.
\]
Since $b-a=(s_3-s_1,s_1-s_2,s_2-s_3)$, the right-hand side is
$\norm{a-b}_\infty$. The identity follows from~\eqref{eq:trinorm}.
\end{remark}

\subsection{Equality in the triangle inequality}\label{sec:equality}

Fix a point $p$. Adding the minimizing representations of $p-a$
and $b-p$ gives a representation of $b-a$ with nonnegative
coefficients $t_i(a,p)+t_i(p,b)$. Hence
\begin{equation}\label{eq:via}
 d_T(a,b)\le d_T(a,p)+d_T(p,b).
\end{equation}
Equality holds if and only if the resulting triple is minimizing,
that is, if and only if $t_i(a,p)+t_i(p,b)=0$ for some $i$.
This is equivalent to
\[
 t_i(a,p)=t_i(p,b)=0\qquad\text{for some }i.
\]
In this case, by the uniqueness of the minimizing triple,
\begin{equation}\label{eq:split}
 t_j(a,b)=t_j(a,p)+t_j(p,b)\qquad\text{for all }j.
\end{equation}

\begin{figure}[htbp]
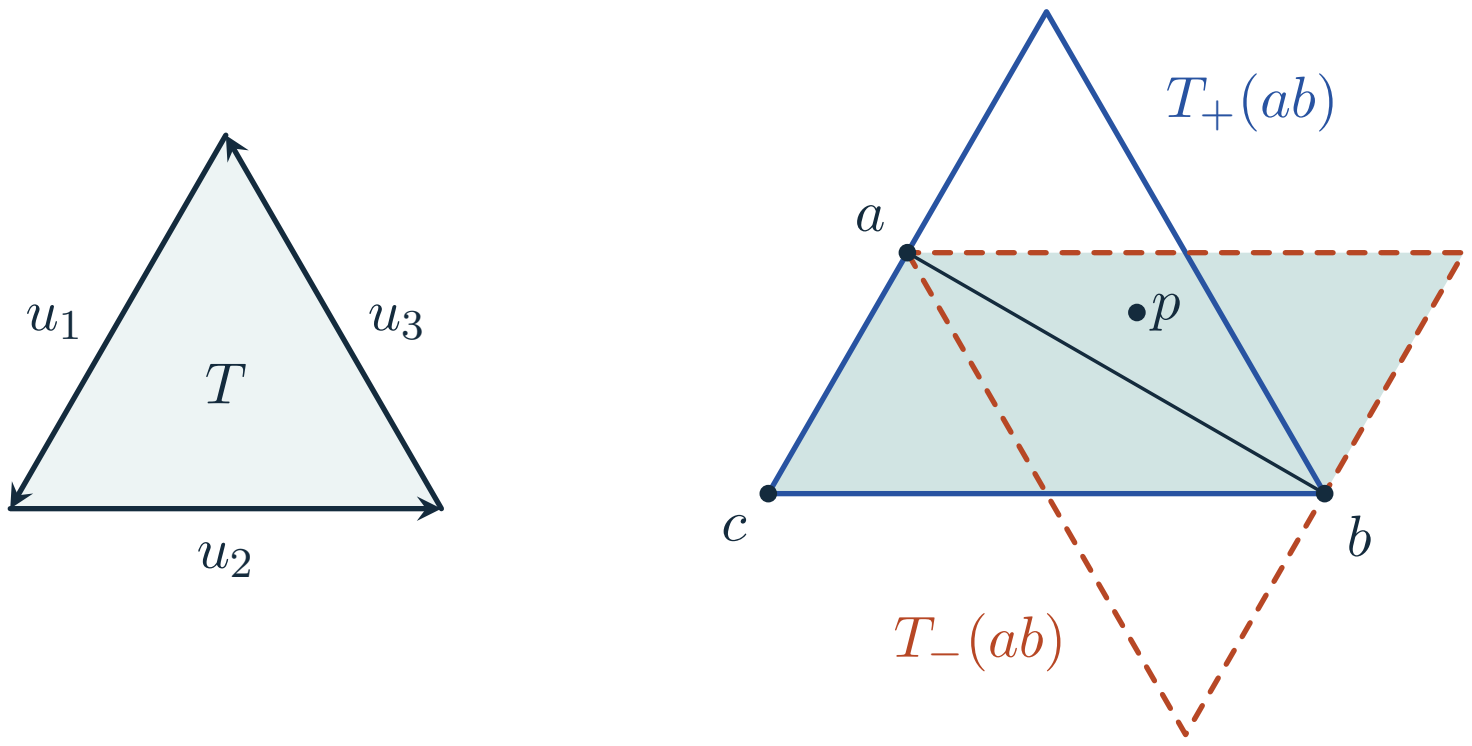

 \centering
 \equalityregion
 \caption{The side vectors of $T$ (left) and the parallelogram
 of equality in~\eqref{eq:via} (right). The half containing $c$
 lies in $T_+(ab)$ and the other half lies in $T_-(ab)$.}
 \label{fig:directed}
\end{figure}

Let us see what equality means geometrically. Fix distinct points
$a,b$. By cyclically permuting the coordinates
and the side vectors, we may assume that $t_3(a,b)=0$. Put
$s=t_1(a,b)$ and $t=t_2(a,b)$, so that $b-a=s u_1+t u_2$.
We claim that equality in~\eqref{eq:via} holds precisely for
the points
\[
 p=a+\lambda u_1+\mu u_2,\qquad
 0\le\lambda\le s,\quad 0\le\mu\le t.
\]
Indeed, if equality holds, then by~\eqref{eq:split},
\[
 t_3(a,p)+t_3(p,b)=t_3(a,b)=0.
\]
Thus $t_3(a,p)=0$ and $p-a=t_1(a,p)u_1+t_2(a,p)u_2$.
Again by~\eqref{eq:split}, $t_1(a,p)\le s$ and $t_2(a,p)\le t$.
Conversely, for a point $p$ as above, we have
\[
 p-a=\lambda u_1+\mu u_2,\qquad
 b-p=(s-\lambda)u_1+(t-\mu)u_2.
\]
Both representations are minimizing, since their coefficients
are nonnegative and their third coefficients vanish. Hence
equality holds in~\eqref{eq:via}.

The resulting parallelogram is shaded in Figure~\ref{fig:directed}.
If $s$ or $t$ is zero, it reduces to $[a,b]$, which lies in
both $T_+(ab)$ and $T_-(ab)$. Otherwise, the diagonal $[a,b]$
divides it into two triangles. We show that one lies in $T_+(ab)$
and the other in $T_-(ab)$.

Consider the vertex $c=a+s u_1=b-t u_2$ of the parallelogram.
Since $u_1=(-1,1,0)$ and $u_2=(0,-1,1)$, we have
\[
 c_1=b_1,\qquad c_2=a_2+s=b_2+t,\qquad c_3=a_3.
\]
Thus $c_i\ge\min\{a_i,b_i\}$ for every $i$, so $c\in T_+(ab)$
by~\eqref{eq:tri}. By convexity, $T_+(ab)$ contains the triangle
with vertices $a,b,c$.
Reflection in the midpoint of $[a,b]$ takes this triangle to
the other half of the parallelogram and $T_+(ab)$ to $T_-(ab)$.

\subsection{A lemma on red-blue max-sum matchings}
We direct each edge $ab$ from the red point $a$ to the blue
point $b$ and give it weight $d_T(a,b)$.

The following lemma is the red-blue analogue of
Lemma~\ref{lem:weights}. In Section~\ref{sec:weights} we minimized
the sum of the radii. Here, on summing~\eqref{eq:via} over a
red-blue perfect matching, we count $d_T(a,p)$ once for each
red point $a$ and $d_T(p,b)$ once for each blue point $b$.
We therefore minimize the sum of these distances over $p$.

In the lemma we allow a red point and a blue point to coincide,
keeping their labels distinct. In Section~\ref{sec:cycle} we
shall apply it to a red and a blue copy of the same set.

\begin{lemma}\label{lem:redblue}
Let $R$ and $B$ be sets of $n$ red and $n$ blue points in $V$,
respectively, where $n\ge1$. Let $\M$ be a red-blue max-sum
matching with respect to $d_T$. The function
\[
 F(p)=\sum_{a\in R}d_T(a,p)+\sum_{b\in B}d_T(p,b),\qquad p\in V,
\]
attains its minimum. At any minimizing point $p$, we have
$d_T(a,b)=d_T(a,p)+d_T(p,b)$ for every $ab\in\M$.
\end{lemma}

\begin{proof}
Let us first verify that a minimum exists. Taking $s_3=0$
in~\eqref{eq:shift}, we see that $d_T$ is continuous, since
$s_1$ and $s_2$ depend linearly on $b-a$. Moreover,
$\norm{u_i}_\infty=1$ for each $i$, so
\[
 \norm{b-a}_\infty\le\sum_{i=1}^3 t_i(a,b)=3d_T(a,b).
\]
Thus $F(p)$ tends to infinity as $\norm{p}_\infty$ tends to
infinity. It follows by compactness that $F$ attains its minimum.

Fix a minimizing point $p$. For any red-blue perfect matching
$\M'$, summing~\eqref{eq:via} over its edges gives
\[
 \sum_{ab\in\M'}d_T(a,b)
 \le \sum_{ab\in\M'}\bigl(d_T(a,p)+d_T(p,b)\bigr)=F(p).
\]
It suffices to find one matching attaining this bound. Indeed,
since $\M$ has maximum weight, it then also attains the bound.
Consequently, equality holds in~\eqref{eq:via} on every edge
of $\M$.

\smallskip
Join $a\in R$ to $b\in B$ if equality holds in~\eqref{eq:via},
that is, if $t_i(a,p)=t_i(p,b)=0$ for some $i$. For $A\subseteq R$,
let $N(A)$ be the set of its neighbors in $B$. By Hall's theorem,
it suffices to show that $|N(A)|\ge |A|$ for every $A\subseteq R$.

Fix a nonempty set $A\subseteq R$ and put
\[
 I=\{i:t_i(a,p)=0\text{ for some }a\in A\}.
\]
Thus $b\in N(A)$ if and only if $t_i(p,b)=0$ for some $i\in I$.
Suppose first that $I=\{1,2,3\}$. For each $b\in B$, the minimizing
triple for $b-p$ has a zero entry, say $t_i(p,b)=0$. Since $i\in I$,
there is an $a\in A$ with $t_i(a,p)=0$. Hence $b\in N(A)$, and
$|N(A)|=|B|=n\ge |A|$.

We may now assume that $I$ is a proper subset of $\{1,2,3\}$.
Recall from~\eqref{eq:shift} that for any representation the
directed distance is the average of its coefficients minus
their minimum. For each $a\in A$, all zero entries of the
minimizing triple for $p-a$ have indices in $I$. To increase
the minimum for every such $a$, we shall add the same small
number to the coefficients indexed by $I$.

Choose $\delta>0$ smaller than every positive coefficient
$t_i(a,p)$ or $t_i(p,b)$, where $a\in R$ and $b\in B$, and put
\[
 q=p+\delta\sum_{i\in I}u_i.
\]
To represent $q-a=(p-a)+(q-p)$, we add $\delta$ to each
$t_i(a,p)$ with $i\in I$. To represent $b-q=(b-p)-(q-p)$,
we subtract $\delta$ from each $t_i(p,b)$ with $i\in I$.
Applying~\eqref{eq:shift} to these two representations, we obtain
\[
 \begin{aligned}
 d_T(a,q)-d_T(a,p)
 &=\frac{\delta|I|}{3}
   -\min_i\bigl(t_i(a,p)+\delta\mathbf{1}_{i\in I}\bigr),\\
 d_T(q,b)-d_T(p,b)
 &=-\frac{\delta|I|}{3}
   -\min_i\bigl(t_i(p,b)-\delta\mathbf{1}_{i\in I}\bigr).
 \end{aligned}
\]
The first minimum is nonnegative for all $a\in R$. For $a\in A$
it equals $\delta$, since all zero entries increase by $\delta$
and the positive entries were greater than $\delta$.

The second minimum equals $-\delta$ if $b\in N(A)$, since at
least one zero entry decreases by $\delta$. If $b\notin N(A)$,
all zero entries remain unchanged and the positive ones stay
positive, so the minimum is zero.

Sum the first identity over $a\in R$ and the second over $b\in B$.
The terms $\delta|I|/3$ and $-\delta|I|/3$ cancel since $|R|=|B|$.
Thus
\[
 0\le F(q)-F(p)
 \le -\delta|A|+\delta|N(A)|,
\]
where the first inequality follows from the choice of $p$.
Hence $|N(A)|\ge |A|$, and Hall's theorem gives the desired
perfect matching.
\end{proof}

\section{Red-blue matchings and Hamiltonian cycles}\label{sec:applications}

We now prove Theorems~\ref{thm:matching-existence}
and~\ref{thm:cycle-existence} in stronger forms. Fix a cyclic
order of the vertices of $T$ and give each directed edge $a\to b$
the weight $d_T(a,b)$ defined in Section~\ref{sec:directed}.
As before, we may work in the plane $V$.

\subsection{Red-blue matchings}\label{sec:colored}
We direct each edge from red to blue.

\begin{theorem}[Stronger form of Theorem~\ref{thm:matching-existence}]\label{thm:colored}
Let $S$ be a set of $2n$ distinct points in the plane, $n\ge1$,
of which $n$ are red and $n$ are blue. Let $\M$ be a red-blue max-sum
matching of $S$ with respect to $d_T$.
There is a map $\varepsilon:\M\to\{+,-\}$ such that
\[
 \bigcap_{ab\in\M}T_{\varepsilon(ab)}(ab)\ne\varnothing.
\]
\end{theorem}

\begin{proof}
Let $R$ and $B$ be the sets of red and blue points, respectively.
Choose a point $p$ minimizing the function $F$ of
Lemma~\ref{lem:redblue}. By the lemma, for every $ab\in\M$,
\[
 d_T(a,b)=d_T(a,p)+d_T(p,b).
\]
By Section~\ref{sec:equality}, this places $p$ in the parallelogram
with opposite vertices $a,b$ shown in Figure~\ref{fig:directed}.
This parallelogram lies in $T_+(ab)\cup T_-(ab)$, even when
it reduces to a segment. Thus for each $ab\in\M$ we can choose a sign
$\varepsilon(ab)$ such that $p\in T_{\varepsilon(ab)}(ab)$.
\end{proof}

\begin{remark}\label{rem:matching-signs}
The proof of Lemma~\ref{lem:redblue} shows that the maximum weight
of a red-blue perfect matching equals $\min_{p\in V}F(p)$.
Fix any minimizing point $p$. For every edge $ab$ that occurs
in a red-blue max-sum matching of the given colored set, the
same point $p$ lies in the parallelogram of Figure~\ref{fig:directed}.
Thus we can choose $\varepsilon(ab)$ independently of the
matching containing $ab$. For instance, take $\varepsilon(ab)=+$
if $p\in T_+(ab)$ and $\varepsilon(ab)=-$ otherwise.
\end{remark}

\subsection{Hamiltonian cycles}\label{sec:cycle}
We call a directed Hamiltonian cycle of maximum total weight
a \emph{max-sum Hamiltonian cycle with respect to $d_T$}.

\begin{theorem}[Stronger form of Theorem~\ref{thm:cycle-existence}]\label{thm:cycle}
Let $C$ be a max-sum Hamiltonian cycle with respect to $d_T$ on
a set $S$ of $n\ge3$ points in the plane. There is a map
$\varepsilon:E(C)\to\{+,-\}$ such that
\[
 \bigcap_{ab\in E(C)}T_{\varepsilon(ab)}(ab)\ne\varnothing.
\]
\end{theorem}

\begin{proof}
Give each point of $S$ a red copy and a blue copy. A red-blue perfect matching
pairs the red copy of each $x$ with the blue copy of $\pi(x)$
for some permutation $\pi$ of $S$. Conversely, every permutation
of $S$ gives such a matching. Its weight is
\[
 \sum_{x\in S}d_T(x,\pi(x)).
\]
A directed Hamiltonian cycle corresponds to a permutation
consisting of a single cycle. We shall show that the maximum
over all permutations is attained by such a permutation.

Apply Lemma~\ref{lem:redblue} to the red and blue copies of $S$.
By~\eqref{eq:roundtrip}, the function to be minimized is
\[
 F(p)=\sum_{x\in S}\bigl(d_T(x,p)+d_T(p,x)\bigr)
     =\frac12\sum_{x\in S}\norm{x-p}_{\bar T}.
\]
Fix a minimizing point $p$. By the lemma, every maximizing
permutation $\pi$ satisfies
\[
 d_T(x,\pi(x))=d_T(x,p)+d_T(p,\pi(x))\qquad\text{for all }x\in S.
\]
Summing over $x$ and using that $\pi$ is a permutation of $S$,
we see that the maximum weight is $F(p)$.

Choose a maximizing permutation $\pi$ with the fewest cycles.
Suppose that there are at least two. Following
Serdyukov~\cite[Lemma~3]{Ser}, we shall join two cycles without
changing the weight.

Fix a cycle $D$ of $\pi$. As $x$ runs through $D$, zeros occur
in at least two positions in the triples
$(t_1(x,\pi(x)),t_2(x,\pi(x)),t_3(x,\pi(x)))$. Indeed, each
triple has a zero entry. If zeros occurred in only one position,
adding the minimizing representations around $D$ would give a
representation of $\sum_{x\in D}(\pi(x)-x)=0$ with exactly one
zero coefficient, since the other two coefficients are sums of
positive numbers. But by~\eqref{eq:representations} with
$s_1=s_2=s_3=0$, all three coefficients in any representation
of zero are equal, a contradiction.

Since there are only three positions, any two cycles have a
position $i$ in common in which a zero occurs. Choose arrows
$a\to b$ and $c\to d$, one from each cycle, with
$t_i(a,b)=t_i(c,d)=0$. Equality holds in~\eqref{eq:via} on both
arrows. Hence, by~\eqref{eq:split},
\[
 t_i(a,p)+t_i(p,b)=t_i(a,b)=0,\qquad
 t_i(c,p)+t_i(p,d)=t_i(c,d)=0.
\]
Since the summands are nonnegative, we have
$t_i(a,p)=t_i(p,d)=0$ and $t_i(c,p)=t_i(p,b)=0$.
By the equality condition in~\eqref{eq:via}, we can replace
$a\to b$ and $c\to d$ by $a\to d$ and $c\to b$ without changing
the total weight. Indeed,
\begin{align*}
 d_T(a,d)+d_T(c,b)
 &=d_T(a,p)+d_T(p,d)+d_T(c,p)+d_T(p,b)\\
 &=d_T(a,b)+d_T(c,d).
\end{align*}
The exchange joins the two cycles into one. Follow the
first cycle from $b$ to $a$, go to $d$, follow the second cycle
from $d$ to $c$, and return to $b$. If one cycle consists of
a fixed point, the corresponding path has length zero. Thus we
obtain a maximizing permutation with fewer cycles, contrary to
the choice of $\pi$.

Thus some Hamiltonian cycle attains the maximum over all
permutations. Since $C$ has maximum weight among Hamiltonian
cycles, it too attains this bound. By Lemma~\ref{lem:redblue},
equality in~\eqref{eq:via} holds at $p$
on every edge of $C$. As in the proof of Theorem~\ref{thm:colored},
we obtain $p\in T_+(ab)\cup T_-(ab)$ for each edge $ab$ of $C$.
\end{proof}

\begin{remark}
The proof shows that the maximum weight of a directed Hamiltonian
cycle on $S$ equals
\[
 \frac12\min_{p\in V}\sum_{x\in S}\norm{x-p}_{\bar T}.
\]
Fix any minimizing point $p$. By the proof of
Theorem~\ref{thm:cycle}, we have $p\in T_+(ab)\cup T_-(ab)$
for every edge $ab$ of every max-sum Hamiltonian cycle on $S$.
Thus the rule in Remark~\ref{rem:matching-signs} gives a sign
$\varepsilon(ab)$ independent of the cycle containing $ab$.
The same sign works even if two cycles traverse the edge in
opposite directions, since $T_+(ab)=T_+(ba)$ and $T_-(ab)=T_-(ba)$.
\end{remark}

\section*{Acknowledgements}
We thank Arseniy Akopyan for communicating his solution to the
first question in Section~\ref{sec:normintro}.

\subsection*{Use of artificial intelligence}
We originally proved Theorems~\ref{thm:tri}
and~\ref{thm:matching-existence} without AI assistance using some topological ideas.
Astra~6.3 subsequently found a proof of Theorem~\ref{thm:sym} using the radii lemma.
This led us to reorganize the paper so that the proofs of
all results rely on the same idea. ChatGPT also assisted with the proofs,
the exposition, and the figures. 

\subsection*{Funding}
The fourth author was partially supported by NSF grant~\mbox{DMS-2349045}.

\end{document}